\documentclass[a4paper]{amsart}
\usepackage{amsmath,amstext,amssymb,amsfonts,amscd,amsthm}
\usepackage[numbers,sort&compress]{natbib}
\IfFileExists{mathdots.sty}{\usepackage{mathdots}}{}
\usepackage{mathrsfs,enumerate}
\IfFileExists{extarrows.sty}{\usepackage{extarrows}}{}
\usepackage{mathrsfs}  
\IfFileExists{dsfont.sty}{\usepackage{dsfont}}{}  
\usepackage{graphicx,color}
\usepackage{tikz}
\usepackage{stfloats}
\usetikzlibrary{3d,calc,patterns,graphs,arrows}
\usepackage{tikz-cd,array,diagbox}
\usepackage{changepage}
\usepackage{geometry}
\usepackage[CJKbookmarks=true,unicode,colorlinks,linkcolor=blue,anchorcolor=blue,citecolor=blue]{hyperref}
\usepackage{subfigure}
\numberwithin{equation}{section}

\usepackage{xcolor}
\definecolor{BeanPasteGreen}{RGB}{200,232,200}
\definecolor{WaterBlue}{RGB}{185,220,237}

\newtheorem{definition}{Definition}[section]

\newtheorem{lemma}{Lemma}[section]
\newtheorem{theorem}{Theorem}[section]
\newtheorem{corollary}{Corollary}[section]

\newtheorem{property}{Property}[section]

\newtheorem{remark}{Remark}[section]

\numberwithin{equation}{section}

\newcommand{\op}[1]{\operatorname{#1}} 

\newcommand{\ds}{\displaystyle}

\newcommand{\p}{\partial}

\newcommand{\sm}{\setminus}

\newcommand{\set}[1]{\left\{#1\right\}}

\newcommand{\frb}[1]{\left(#1\right)}
\newcommand{\Frb}[1]{\left[#1\right]}

\newcommand{\ol}{\overline}

\newcommand{\wt}{\widetilde}

\newcommand{\Glra}{\Longleftrightarrow}

\newcommand{\Z}{\mathbb Z}

\newcommand{\R}{\mathbb R}

\renewcommand{\a}{\alpha}

\providecommand{\G}{}
\renewcommand{\G}{\Gamma}
\renewcommand{\d}{\delta}

\newcommand{\ve}{\varepsilon}

\renewcommand{\l}{\lambda}
\renewcommand{\L}{\Lambda}

\newcommand{\s}{\sigma}

\newcommand{\vp}{\varphi}

\allowdisplaybreaks[3]

\hypersetup{
urlcolor=blue,
pdftitle={Sharp Liouville theorems for semiconvex solutions of the k-Hessian equation in a half-space},
pdfkeywords={k-Hessian equation, Liouville theorem, semiconvex solution, half-space}
}

\begin{document}

\title[A sharp Liouville theorem for the $k$-Hessian equation in the half-space]
{A sharp Liouville theorem for the $k$-Hessian equation in the half-space}

\author{Zhisu Li}
\address{School of Mathematics and Center for Nonlinear Studies,
Northwest University, Xi'an, 710127, People's Republic of China}
\email{lizhisu@nwu.edu.cn}

\author{Ke Wu}
\address{School of Mathematics and Center for Nonlinear Studies,
Northwest University, Xi'an, 710127, People's Republic of China}
\email{wuke@med.nwu.edu.cn}

\date{December 28, 2026.}

\begin{abstract}
We prove that any $C^2$ solution of $\s_k(D^2u)=C_n^k$ ($1<k<n$)
in the half-space with prescribed quadratic boundary data must be
a quadratic polynomial provided that $D^2u\geq-AI_n$ for some
$0\leq A<(n-k)/(k-1)$.
Neither $k$-convexity nor any growth condition is assumed.
The restriction on $A$ is optimal
since there exists a nonquadratic solution satisfying $D^2u>-\frac{n-k}{k-1}I_n$.
\end{abstract}

\maketitle





\section{Introduction}

In this paper, we consider the following Liouville problem for the $k$-Hessian equation
in the half-space
\begin{equation}\label{eqn.sk-half}
\begin{cases}
\s_k(D^2u)=C_n^k\ & \text{in}\ \R^n_+,\\
u(x',x_n)=\dfrac{1}{2}|x'|^2\ & \text{on}\ \set{x_n=0},
\end{cases}
\end{equation}
where $1<k<n$, $C_n^k=\frac{n!}{k!(n-k)!}$,
$u$ is a function defined on $\ol{\R^n_+}$,
and the $k$-Hessian operator $\s_k(D^2u)=\s_k(\l(D^2u))$
denotes the $k$-th elementary symmetric function
of the eigenvalues $\l=\l(D^2u)$ of the Hessian matrix $D^2u$.
We are concerned with solutions of \eqref{eqn.sk-half}
satisfying the semiconvexity condition
\begin{equation}\label{eqn.D2u>-AI}
D^2u\geq-AI_n\quad\text{in}\ \R^n_+
\end{equation}
for some constant $A\geq0$.

For entire solutions of the $k$-Hessian equation
\begin{equation}\label{eqn.sigma-k}
\s_k(D^2u)=1\quad\text{in}\ \R^n,
\end{equation}
a fundamental question is whether $u$ must be a quadratic polynomial
under an appropriate convexity assumption.
For $k=n$, the celebrated theorem of J\"orgens \cite{J54}, Calabi \cite{C58}
and Pogorelov \cite{P72,P78} asserts that
every convex entire solution of the Monge--Amp\`ere equation $\det D^2u=1$ is a quadratic polynomial.
Cheng and Yau \cite{CY86} later gave a geometric proof of this result.
For $k=2$, Chang and Yuan \cite{CY10} proved that any smooth entire solution
of \eqref{eqn.sigma-k} is a quadratic polynomial
provided that $D^2u\geq\frb{\d-\sqrt{\frac{2}{n(n-1)}}}I_n$ in $\R^n$
for some $\d>0$.
In the same paper \cite[page. 660]{CY10},
they conjectured that every smooth
$k$-convex entire solution of \eqref{eqn.sigma-k} satisfying \eqref{eqn.D2u>-AI}
in $\R^n$ for some $A\geq0$ is a quadratic polynomial.
Shankar and Yuan \cite{SY22} settled the conjecture for $k=2$.
This conjecture remains open for $3\leq k\leq n-1$.

For $1<k<n$, Bao, Chen, Guan, and Ji \cite{BCGJ03} proved that every strictly convex
entire solution of \eqref{eqn.sigma-k} is a quadratic polynomial under the quadratic lower bound
\begin{equation}\label{eqn.u>a|x|2-b}
u(x)\geq a|x|^2-b\quad\text{for all sufficiently large}\ |x|,
\end{equation}
where $a>0$ and $b\in\R$.
Li, Ren, and Wang \cite{LRW16} relaxed the strict convexity assumption to $(k+1)$-convexity.
Chu and Dinew \cite{CD23} obtained the same
conclusion for smooth $k$-convex solutions satisfying both \eqref{eqn.u>a|x|2-b}
and the weak $(k+1)$-convexity condition
\begin{equation}\label{eqn.weak-k+1-convex}
\s_{k+1}(D^2u)\geq-K\s_k(D^2u)
\end{equation}
for some constant $K>0$.
For $3\leq k\leq n-1$, Zhang \cite{Z25} proved the Chang--Yuan conjecture
under \eqref{eqn.u>a|x|2-b} via a new concavity inequality,
and Zhou and Zhu \cite{ZZ26} established rigidity for convex entire solutions
without any growth assumption.
Hu and Jiao \cite{HJ26} proved that every smooth entire solution
of \eqref{eqn.sigma-k} satisfying \eqref{eqn.u>a|x|2-b} is a quadratic polynomial.
For related Liouville theorems in $\R^n$,
we also refer the reader to \cite{SY25,LW26b} for the $2$-Hessian equation,
\cite{LR23,RS26} for sum Hessian equations, and
\cite{LS26,LW26c,QYZZ26,CJ26} for Hessian quotient equations.

We now turn to the half-space problem.
For the Monge--Amp\`ere equation $\det D^2u=1$ with $u(x',0)=|x'|^2/2$,
Savin \cite{S14} proved a Liouville theorem for convex solutions
under the assumption that $u(x)=O(|x|^{3-\ve})$ as $|x|\to+\infty$
for some $\ve>0$.
An example in \cite[page 329]{S14} shows that
a growth assumption cannot be omitted altogether, even for strictly convex solutions.
See also Mooney \cite{M18} for the same conclusion
under the double quadratic growth condition
\begin{equation}\label{eqn.growth-double}
a|x|^2\leq u(x)\leq a^{-1}|x|^2
\quad\text{for any}\ x\in\R^n_+\sm B_R
\end{equation}
for some $a\in(0,1)$ and $R>0$.
Zhou \cite{Zhou23} proved that
any convex solution for $k=2$
to the problem \eqref{eqn.sk-half}
with \eqref{eqn.growth-double}
must be a quadratic polynomial.
For $1<k<n$, Jia and Ma \cite{JM25b}
proved that any $k$-convex solution of \eqref{eqn.sk-half} is a quadratic polynomial
if it satisfies the weak $(k+1)$-convexity condition \eqref{eqn.weak-k+1-convex}
and the two-sided quadratic growth condition \eqref{eqn.growth-double}
for some $a\in(0,1)$ and $R>0$.
For convex solutions, they showed that it suffices to assume
\begin{equation}\label{eqn.quadratic-growth}
u(x)\geq a|x|^2\quad\text{in}\ \R^n_+\sm B_R
\end{equation}
for some $a,R>0$.
Recently, the authors \cite{LW26a} extended the result of Jia and Ma \cite{JM25b}
by removing the quadratic upper bound in \eqref{eqn.growth-double}
and replacing weak $(k+1)$-convexity with semiconvexity.
We also refer the reader to \cite{JM25a} for sum Hessian equations,
\cite{ZBW21,JM25c} for parabolic Monge--Amp\`ere and $k$-Hessian equations,
\cite{JYW26} for Hessian quotient equations,
and \cite{LL27} for related problems in exterior domains in the half-space.

\medskip

In view of the Chang--Yuan conjecture and the result of Li and Wu \cite{LW26a},
it is natural to ask whether the quadratic lower bound \eqref{eqn.quadratic-growth}
can be removed for semiconvex solutions of \eqref{eqn.sk-half}
or at least for convex solutions.
We give an affirmative answer for convex solutions
and determine the sharp threshold for the semiconvexity constant $A$ in \eqref{eqn.D2u>-AI}.

Our main result is stated as follows.

\begin{theorem}\label{thm.s-k-Liouville}
Let $1<k<n$ and $0\leq A<\frac{n-k}{k-1}$.
Suppose that $u\in C^2(\ol{\R^n_+})$ is a solution of the problem \eqref{eqn.sk-half}
satisfying the semiconvexity condition \eqref{eqn.D2u>-AI}.
Then $u$ must be a quadratic polynomial of the form
\begin{equation}\label{eqn.u-quadratic}
u(x)=\frac{1}{2}|x|^2+(\a\cdot x')x_n
+\frac{(k-1)|\a|^2}{2(n-1)}x_n^2+cx_n,
\end{equation}
where $c\in\R$ is arbitrary and $\a\in\R^{n-1}$ satisfies $|\a|^2\leq\frac{(n-1)(1+A)^2}{n-k-(k-1)A}$.
\end{theorem}

Taking $A=0$ in Theorem \ref{thm.s-k-Liouville},
we immediately obtain the following corollary.

\begin{corollary}
Let $1<k<n$.
Then any convex solution $u\in C^2(\ol{\R^n_+})$ of the problem \eqref{eqn.sk-half}
must be a quadratic polynomial.
\end{corollary}
\vspace{-0.1cm}
Throughout this paper, for simplicity, we set
\[
A_0:=\frac{n-k}{k-1}
\quad\text{and}\quad
A_1:=1+A_0=\frac{n-1}{k-1}.
\]

\begin{remark}\label{rmk.sharp}
The restriction $A<\frac{n-k}{k-1}$ in Theorem \ref{thm.s-k-Liouville} is sharp.
Indeed, inspired by the example in \cite[page 329]{S14},
we may consider the function
\[
u(x)=\frac{1}{2}|x|^2
+A_1\frb{\frac{x_n^3}{6}-\frac{x_{n-1}^2x_n}{2(1+x_n)}}\
\text{for any}\
x=(x'',x_{n-1},x_n)\in\R^{n-2}\times\R\times\R_+.
\]
A direct computation gives
\begin{gather*}
D^2u+A_0I_n=A_1
\begin{pmatrix}
I_{n-2}&0&0\\[4pt]
0&\dfrac{1}{1+x_n}&-\dfrac{x_{n-1}}{(1+x_n)^2}\\[6pt]
0&-\dfrac{x_{n-1}}{(1+x_n)^2}
&1+x_n+\dfrac{x_{n-1}^2}{(1+x_n)^3}
\end{pmatrix}
>0,
\\
u_{n-1,n-1}(te_n)=-A_0+\frac{A_1}{1+t}\to-A_0
\quad\text{as}\ t\to+\infty,
\\
\s_\ell(D^2u)=C_n^\ell
+\frac{(n-1)(k-\ell)}{(k-1)^2}C_{n-1}^{\ell-1}
\frb{\frac{x_n^2}{1+x_n}
+\frac{x_{n-1}^2}{(1+x_n)^3}}>0
\quad\text{for any}\ \ell\in\Z_{[1,k]}.
\end{gather*}
Thus, $u$ is a $k$-convex and semiconvex nonquadratic solution
of the problem \eqref{eqn.sk-half}.

\medskip

Theorem \ref{thm.s-k-Liouville},
together with the above example,
gives a sharp half-space version of the Chang--Yuan conjecture.
Somewhat surprisingly,
for $k=2$, the Liouville theorem holds in $\R^n$ for every $A\geq0$ without any growth assumption
(see \cite{SY22}),
whereas it fails in $\R^n_+$ for every $A\geq n-2$.
\end{remark}

\medskip

We briefly outline the proof of Theorem \ref{thm.s-k-Liouville}.
Our first key observation is that the restriction $A<A_0$
enables us to obtain a uniform boundary Hessian estimate
\begin{equation}\label{eqn.boundary-C2}
\sup_{x'\in\R^{n-1}}|D^2u(x',0)|\leq C(n,k,A),
\end{equation}
since the equation and the boundary condition in \eqref{eqn.sk-half},
together with the semiconvexity condition \eqref{eqn.D2u>-AI}, imply that
\vspace{-0.2cm}
\begin{gather*}
D_{x'}^2u=I_{n-1},\quad
u_{nn}=1+\frac{1}{A_1}|D_{x'}u_n|^2,\\
(A_0-A)|D_{x'}u_n|^2\leq A_1(1+A)^2
\quad\text{on}\ \set{x_n=0}.
\end{gather*}
The same calculation shows that $\l(D^2u)\in\G_k$ on $\set{x_n=0}$.
The Maclaurin inequalities and a continuity argument then give the
$k$-convexity of $u$ in $\R^n_+$.

Next, the main difficulty is to extend \eqref{eqn.boundary-C2}
to the global Hessian estimate
(see Lemma \ref{lem.global-C2})
\begin{equation}\label{eqn.D2u-upper}
\sup_{\R^n_+}|D^2u|\leq C(n,k,A).
\end{equation}
To this end, we subtract $u_n(0)x_n$ from $u$
and still denote the resulting function by $u$.
By \eqref{eqn.boundary-C2} and \eqref{eqn.D2u>-AI}, we have
\begin{equation}\label{eqn.u-lower}
u(x)\geq\frac{1}{4}|x'|^2-Cx_n^2\quad\text{for any}\ x\in\R^n_+.
\end{equation}
Starting from this lower bound,
we construct a quadratic barrier
to establish a quadratic upper bound for $u$.
Together with the semiconvexity of $u$, this gives
\begin{equation}\label{eqn.u-Du-bounds}
|u(x)|\leq C|x|^2\quad\text{and}\quad
|Du(x)|\leq C|x|
\quad\text{in}\ \R^n_+.
\end{equation}
Since the sections $\set{u<h}$ of $u$ may still be unbounded,
we add a suitable multiple of $x_n$ to each rescaled solution and set
\[
v_R(x):=\frac{u(Rx)}{R^2}+C_1x_n
\quad\text{and}\quad
U_R:=\set{x\in B_2^+:v_R(x)<1}.
\]
By the lower bound \eqref{eqn.u-lower}, choosing $C_1>0$ sufficiently large,
independently of $R$, we have
\[
v_R(x)\geq\frac{1}{4}|x|^2\quad\text{in}\ \ol{B_2^+}.
\]
In particular, $v_R\geq1$ on $\p B_2\cap\set{x_n>0}$,
and hence $v_R=1$ on $\p U_R\cap\set{x_n>0}$.
A Pogorelov-type estimate
\[
(1-v_R)^4|D^2v_R|\leq C(n,k,A)\quad\text{in}\ U_R
\]
then gives the desired estimate \eqref{eqn.D2u-upper}.

Finally, differentiating the equation and the boundary condition
in \eqref{eqn.sk-half} with respect to $x_i$ for any $i\in\Z_{[1,n-1]}$,
we obtain
\[
L_u(u_i-x_i)=0\quad\text{in}\ \R^n_+,\quad
u_i-x_i=0\quad\text{on}\ \set{x_n=0},
\]
where $L_u:=\sum_{p,q=1}^n\frac{\p\s_k}{\p u_{pq}}\p_{pq}$ is the linearized operator of $\s_k$ at $D^2u$.
The global Hessian estimate \eqref{eqn.D2u-upper} ensures that
$L_u$ is uniformly elliptic and $|D(u_i-x_i)|$ is bounded in $\R^n_+$.
By Lemma \ref{lem.linear},
$u_i-x_i$ must be a constant multiple of $x_n$.
Integrating with respect to $x'$ and using the equation,
we obtain \eqref{eqn.u-quadratic}.

\section{Preliminaries}

Recall that the $k$-th elementary symmetric function is defined by
\[
\s_k(\l):=\sum_{1\leq i_1<i_2<\cdots<i_k\leq n}\l_{i_1}\l_{i_2}\cdots \l_{i_k}
\]
for any $\l\in\R^n$ and $k\in\Z_{[1,n]}$.
By convention, we set $\s_0=1$ and $\s_k=0$ for $k>n$ or $k<0$.
Furthermore, we denote by $\s_{k;i}(\l)$ and $\s_{k;ij}(\l)$
the $k$-th elementary symmetric functions obtained 
by deleting $\l_i$ and both $\l_i,\l_j$ ($i\neq j$), respectively.
The G{\aa}rding cone $\G_k$ is defined by
\[
\G_k:=\set{\l\in\R^n:\s_j(\l)>0\ \text{for all}\ j\in\Z_{[1,k]}}.
\]

\begin{definition}\label{def.k-convex}
Let $1\leq k\leq n$ and let $U\subset\R^n$ be a domain.
A function $u\in C^2(U)$ is called $k$-convex if $\l(D^2u(x))\in\G_k$ for all $x\in U$.
\end{definition}

We collect some elementary properties of $\s_k$.

\begin{property}\label{prop.sk}
Let $1<k\leq n$ and $\l=(\l_1,\dots,\l_n)\in\G_k$.
Then the following assertions hold.
\begin{enumerate}[\quad(i)]
\item The cone $\G_k$ is convex and $\s_k^{1/k}$ is concave in $\G_k$.

\item
$\dfrac{\p\s_k(\l)}{\p\l_i}=\s_{k-1;i}(\l)>0$
and $\dfrac{\p^2\s_k(\l)}{\p\l_i\p\l_j}=\s_{k-2;ij}(\l)>0$
for any $i,j\in\Z_{[1,n]}$ with $i\neq j$.

\item
$\ds\frb{\frac{\s_k(\l)}{C_n^k}}^{1/k}
\leq\frb{\frac{\s_j(\l)}{C_n^j}}^{1/j}$ for any $j\in\Z_{[1,k]}$.

\item
If $\l_1\geq\l_2\geq\cdots \geq\l_n$,
then $\l_1\s_{k-1;1}(\l)\geq\frac{k}{n}\s_k(\l)$.
\end{enumerate}
\end{property}

\begin{proof}
See \cite{CNS85,LT94} for \textit{(i)}--\textit{(iii)}.
We prove \textit{(iv)}.
Indeed, since $\s_k(\l)=\l_1\s_{k-1;1}(\l)+\s_{k;1}(\l)$,
it suffices to consider the case $\s_{k;1}>0$, which implies $k<n$.
By \textit{(ii)} and $\s_{k;1}>0$, it follows that $(\l_2,\dots,\l_n)\in\G_k$.
Applying \textit{(iii)}, we obtain
\[
\frac{k}{n-k}\frac{\s_{k;1}(\l)}{\s_{k-1;1}(\l)}
=\frac{\s_{k;1}(\l)/C_{n-1}^k}{\s_{k-1;1}(\l)/C_{n-1}^{k-1}}
\leq\frb{\frac{\s_{k;1}(\l)}{C_{n-1}^k}}^{1/k}
\leq\frac{\s_{1;1}}{n-1}\leq\l_1.
\]
Consequently,
\[
\s_k=\l_1\s_{k-1;1}+\s_{k;1}
\leq\frb{1+\frac{n-k}{k}}\l_1\s_{k-1;1}
=\frac{n}{k}\l_1\s_{k-1;1},
\]
which proves \textit{(iv)}.
\end{proof}

\begin{lemma}\label{lem.sigma-block}
Let $1<k<n$.
Let $M_0$ be a real symmetric matrix of order $2$
and $M:=\op{diag}(I_{n-2},M_0)$.
Then
\begin{equation}\label{eqn.sigma-k-block}
\s_k(M)=C_n^k\quad\Glra\quad\det(M_0+A_0 I_2)=A_1^2.
\end{equation}
Furthermore, if $\det(M_0+A_0 I_2)=A_1^2$ and $M_0+A_0 I_2>0$, then $\l(M)\in\G_k$.
\end{lemma}

\begin{proof}
Expanding $\s_j(M)$ in terms of the principal minors of $M$,
for any $j\in\Z_{[2,k]}$,
we have
\begin{align*}
\s_j(M)-C_n^j
=C_{n-2}^{j-1}(\op{tr}M_0-2)+C_{n-2}^{j-2}(\det M_0-1)
=C_{n-2}^{j-2}\Frb{\frac{n-j}{j-1}(\op{tr}M_0-2)+\det M_0-1}.
\end{align*}
Taking $j=k$ and recalling that $A_0=(n-k)/(k-1)$ and $A_1=1+A_0$, we obtain
\begin{align*}
\s_k(M)-C_n^k
&=C_{n-2}^{k-2}\Frb{A_0(\op{tr}M_0-2)+\det M_0-1}\\
&=C_{n-2}^{k-2}\Frb{\det M_0+A_0\op{tr}M_0+A_0^2-(1+A_0)^2}\\
&=C_{n-2}^{k-2}\Frb{\det(M_0+A_0 I_2)-A_1^2},
\end{align*}
which proves \eqref{eqn.sigma-k-block}.
Suppose now that $\det(M_0+A_0 I_2)=A_1^2$ and $M_0+A_0 I_2>0$.
Then
\[
\op{tr}M_0+2A_0
=\op{tr}(M_0+A_0 I_2)\geq2\sqrt{\det(M_0+A_0 I_2)}=2A_1.
\]
Thus $\op{tr}M_0\geq2$ and $\s_1(M)=n-2+\op{tr}M_0\geq n$.
Since $(n-j)/(j-1)\geq A_0$ for $2\leq j\leq k$,
the above expansion gives $\s_j(M)\geq C_n^j$ for all such $j$. Hence $\l(M)\in\G_k$.
\end{proof}

\section{Global Hessian estimate}

\begin{lemma}\label{lem.global-C2}
Let $1<k<n$ and $A\geq0$.
Suppose that $u\in C^4(\R^n_+)\cap C^2(\ol{\R^n_+})$
is a $k$-convex solution of \eqref{eqn.sk-half}
satisfying \eqref{eqn.D2u>-AI}.
Assume that $Du(0)=0$ and
\begin{equation}\label{eqn.D2u-boundary}
|D^2u|\leq C_0\quad\text{on}\ \set{x_n=0}
\end{equation}
for some constant $C_0>0$.
Then there exists a constant $C=C(n,k,A,C_0)>0$ such that
\begin{equation}\label{eqn.global-C2}
|u(x)|\leq C|x|^2,\quad |Du(x)|\leq C|x|,\quad |D^2u(x)|\leq C
\quad\text{for any}\ x\in\ol{\R^n_+}.
\end{equation}
\end{lemma}

\medskip

\begin{proof}
Throughout the proof, $C$ denotes a positive constant depending only on $n,k,A,C_0$
and may change from line to line.
We divide the proof into four steps.

\medskip

\textit{Step 1. The quadratic bound for $u$.}
Since $u_n(0)=0$, it follows from \eqref{eqn.D2u-boundary} that
$|u_n(x',0)|\leq C_0|x'|$ for any $x'\in\R^{n-1}$.
Thus, by $u_{nn}\geq-A$, we have
\begin{equation}\label{eqn.un-lower}
u_n(x)\geq u_n(x',0)-Ax_n\geq-C_0|x'|-Ax_n
\quad\text{for any}\ x\in\ol{\R^n_+}.
\end{equation}
Integrating \eqref{eqn.un-lower} with respect to $x_n$ and using the boundary condition, we obtain
\begin{equation}\label{eqn.tangential-growth}
u(x)\geq\frac{1}{2}|x'|^2-C_0|x'|x_n-\frac{A}{2}x_n^2
\geq a|x'|^2-bx_n^2,
\end{equation}
where $a:=1/4$ and $b:=C_0^2+A/2$.

Next, to establish the upper bound for $u$,
we first claim that for any $h>0$,
there exists $x'_h\in\R^{n-1}$ such that
\begin{equation}\label{eqn.global-xh}
|x'_h|\leq Ch\quad\text{and}\quad u(x'_h,h)\leq Ch^2.
\end{equation}
Indeed, we consider the barrier function
\begin{equation}\label{eqn.barrier}
w(x):=\frac{a}{2}|x'|^2+Kx_n^2+hx_n
\end{equation}
in the cylinder $Q_h:=\set{x\in\R^n:|x'|<K_1h,\ 0<x_n<h}$,
where $K,K_1>0$ are constants to be determined.
Choosing $K=K(n,k)>0$ sufficiently large, we have
\begin{equation}\label{eqn.barrier-sk}
\s_k(D^2w)=C_{n-1}^ka^k+2KC_{n-1}^{k-1}a^{k-1}>C_n^k=\s_k(D^2u)
\quad\text{in}\ Q_h.
\end{equation}
Clearly, $w(x',0)\leq u(x',0)$ with equality at $x'=0$.
Choose $K_1>0$ so large that $aK_1^2/2\geq b+K+1$.
Then, by \eqref{eqn.tangential-growth}, on $\p Q_h\cap\set{|x'|=K_1h}$ we have
\[
u(x)-w(x)\geq\frac{a}{2}|x'|^2-(b+K)x_n^2-hx_n
\geq\frb{\frac{aK_1^2}{2}-b-K-1}h^2\geq0.
\]
If $w(x',h)\leq u(x',h)$ for all $|x'|\leq K_1h$, then $w\leq u$ on $\p Q_h$.
By \eqref{eqn.barrier-sk} and the comparison principle, $w\leq u$ in $Q_h$.
Since $w(0)=u(0)=0$, this implies $h=w_n(0)\leq u_n(0)=0$, a contradiction.
Hence there exists $x'_h$ with $|x'_h|<K_1h$ such that
\[
u(x'_h,h)<w(x'_h,h)\leq\frb{\frac{aK_1^2}{2}+K+1}h^2,
\]
which proves \eqref{eqn.global-xh}.

Now given any $x\in\R^n_+$, we take $h=2x_n$ in \eqref{eqn.global-xh} and write
\[
x=\frac{1}{2}(x'_h,h)+\frac{1}{2}(2x'-x'_h,0).
\]
Since $u(x)+A|x|^2/2$ is convex in $\ol{\R^n_+}$, it follows from
\eqref{eqn.global-xh} and the boundary condition that
\begin{align*}
u(x)&\leq\frac{1}{2}\frb{u(x'_h,h)+\frac{A}{2}(|x'_h|^2+h^2)}
+\frac{1+A}{4}|2x'-x'_h|^2\\
&\leq Ch^2+C|x'|^2\leq C|x|^2.
\end{align*}
Together with \eqref{eqn.tangential-growth}, this gives
\begin{equation}\label{eqn.u<x2}
|u(x)|\leq C|x|^2\quad\text{for any}\ x\in\ol{\R^n_+}.
\end{equation}

\medskip

\textit{Step 2. The gradient estimate.}
For any $x\in\ol{\R^n_+}\sm\set{0}$, let $h:=|x|$.
For any unit vector $e$ with $e\cdot e_n\geq0$, the semiconvexity of $u$
and \eqref{eqn.u<x2} give
\[
Du(x)\cdot e\leq\frac{u(x+he)-u(x)}{h}+\frac{A}{2}h\leq C|x|.
\]
Taking $e=\pm e_i$ for $i\in\Z_{[1,n-1]}$ and $e=e_n$, we obtain
\[
|D_{x'}u(x)|\leq C|x|,\quad u_n(x)\leq C|x|.
\]
Combining this with \eqref{eqn.un-lower} and recalling that $Du(0)=0$, we have
\begin{equation}\label{eqn.global-Du}
|Du(x)|\leq C|x|\quad\text{for any}\ x\in\ol{\R^n_+}.
\end{equation}

\medskip

\textit{Step 3. Construction of bounded sections.}
Given any $R>0$, write $u_R(x):=\dfrac{1}{R^2}u(Rx)$ in $\ol{\R^n_+}$.
By \eqref{eqn.tangential-growth} and \eqref{eqn.u<x2}, we have
\begin{equation}\label{eqn.global-uR}
a|x'|^2-bx_n^2\leq u_R(x)\leq C|x|^2\quad\text{for any}\ x\in\ol{\R^n_+}.
\end{equation}
Since $\set{u_R<1}$ may be unbounded, we take $r_0:=1/\sqrt a=2$ and set
\[
v(x)=v_R(x):=u_R(x)+(a+b)r_0x_n,\quad U=U_R:=\set{x\in B_{r_0}^+:v(x)<1}.
\]
It follows from \eqref{eqn.global-uR} that
\[
v(x)\geq a|x|^2+(a+b)x_n(r_0-x_n)\geq a|x|^2\quad\text{for any}\ x\in\ol{B_{r_0}^+}.
\]
In particular, $v\geq1$ on $\p B_{r_0}\cap\set{x_n>0}$.
Thus $0\leq v<1$ in $U$ and $v=1$ on $\p U\cap\set{x_n>0}$.
Moreover, by the upper bound in \eqref{eqn.global-uR}, there exists a constant
$r=r(n,k,A,C_0)\in(0,1)$, independent of $R$, such that
\begin{equation}\label{eqn.v-small}
v(x)\leq C|x|^2+(a+b)r_0x_n\leq\frac{1}{2}\quad\text{for any}\ x\in B_r^+.
\end{equation}
In particular, $B_r^+\subset U$.
Since $D^2v(x)=D^2u(Rx)$, $v$ is $k$-convex and satisfies
\[
\s_k(D^2v)=C_n^k,\quad D^2v\geq-AI_n\quad\text{in}\ U.
\]
Moreover, $Dv(x)=R^{-1}Du(Rx)+(a+b)r_0e_n$ and $\ol U\subset\ol{B_{r_0}^+}$.
Thus, by \eqref{eqn.global-Du} and \eqref{eqn.D2u-boundary}, there exists a constant
$K_2=K_2(n,k,A,C_0)>0$, independent of $R$, such that
\begin{equation}\label{eqn.v-bounds}
|Dv|\leq K_2\quad\text{in}\ \ol U\quad\text{and}\quad
|D^2v|\leq K_2\quad\text{on}\ \p U\cap\set{x_n=0}.
\end{equation}

\medskip

\textit{Step 4. The global Hessian estimate.}
We first claim that
\begin{equation}\label{eqn.global-pogorelov}
(1-v)^4|D^2v|\leq C\quad\text{in}\ U.
\end{equation}
To see this, set $\vp:=1-v$, $\d:=1/(4K_2^2)$ and consider
\[
\Phi(x,\xi):=\vp(x)^4e^{\frac{\d}{2}|Dv(x)|^2}v_{\xi\xi}(x)
\quad\text{for any}\ (x,\xi)\in\ol U\times\p B_1.
\]
Let $(x_0,\xi_0)$ be a maximum point of $\Phi$. If $x_0\in\p U$, then $\Phi(x_0,\xi_0)\leq C$
by \eqref{eqn.v-bounds} and the fact that $\vp=0$ on $\p U\cap\set{x_n>0}$.
Suppose now that $x_0\in U$. After a rotation, we may assume that $\xi_0=e_1$ and
$v_{ij}(x_0)=\l_i\d_{ij}$ with $\l_1\geq\cdots \geq\l_n\geq-A$.
Since $0<\vp\leq1$ in $U$ and $\d|Dv|^2\leq1/4$,
we have $\Phi(x_0,e_1)\leq e^{1/8}\vp(x_0)\l_1$.
Thus we may assume that
\[
\vp(x_0)\l_1\geq\max\set{3(A+1),2/\d}.
\]
Let $\wt\l_1$ be the largest eigenvalue of $D^2v-\op{diag}(0,1,\dots,1)$.
Clearly, $\wt\l_1(x_0)=\l_1>0$ is simple.
Then
\begin{align*}
\vp(x)^4e^{\frac{\d}{2}|Dv(x)|^2}\wt\l_1(x)
\leq\max_{\xi\in\p B_1}\Phi(x,\xi)
\leq \Phi(x_0,e_1)
=\vp(x_0)^4e^{\frac{\d}{2}|Dv(x_0)|^2}\wt\l_1(x_0).
\end{align*}
Taking logarithms, we see that the function
\[
P(x):=4\ln\vp(x)+\frac{\d}{2}|Dv(x)|^2+\ln\wt\l_1(x)
\]
attains a local maximum at $x_0$.
Differentiating the eigenvalue equation at $x_0$, we have
\[
(\wt\l_1)_i=v_{11i}\quad\text{and}\quad
(\wt\l_1)_{ii}=v_{11ii}+2\sum_{p>1}\frac{v_{1pi}^2}{\l_1-\l_p+1}.
\]
Differentiating $\s_k(D^2v)=C_n^k$ gives $\sum_i\s_k^{ii}v_{iil}=0$ for any $l\in\Z_{[1,n]}$.
Differentiating the equation twice in the $x_1$-direction
and using the concavity of $\s_k^{1/k}$, we obtain
\[
\sum_i\s_k^{ii}v_{11ii}
=-\sum_{i,j,p,q}\sigma_k^{ij,pq}v_{ij1}v_{pq1}
=-\sum_{i\neq j}\s_k^{ii,jj}v_{ii1}v_{jj1}
+\sum_{i\neq j}\s_k^{ii,jj}v_{ij1}^2
\geq2\sum_{i>1}\s_k^{11,ii}v_{11i}^2.
\]
Since $\s_k^{ii}-\s_k^{11}=(\l_1-\l_i)\s_k^{11,ii}$ and $\l_i\geq-A$ for all $i>1$
and $\l_1\geq3(A+1)$, we have
\begin{align*}
\sum_i\s_k^{ii}(\wt\l_1)_{ii}
&\geq2\sum_{i>1}\s_k^{11,ii}v_{11i}^2
+2\sum_{p>1}\frac{\s_k^{11}v_{1p1}^2}{\l_1-\l_p+1}
=2\sum_{i>1}\frb{\s_k^{11,ii}
+\frac{\s_k^{11}}{\l_1-\l_i+1}}v_{11i}^2
\\
&=2\sum_{i>1}\frac{\s_k^{ii}+\s_k^{11,ii}}{\l_1-\l_i+1}v_{11i}^2
\geq\frac{3}{2\l_1}\sum_{i>1}\s_k^{ii}v_{11i}^2.
\end{align*}
On the other hand, by $P_i=0$, we have
\[
\frac{v_{11i}}{\l_1}=\frac{4v_i}{\vp}-\d v_i\l_i
\quad\text{and}\quad
\frac{4v_i^2}{\vp^2}=\frac{1}{4}\frb{\frac{v_{11i}}{\l_1}+\d v_i\l_i}^2
\leq\frac{1}{2}\frb{\frac{v_{11i}}{\l_1}}^2+\frac{\d}{8}\l_i^2\
\text{for all}\ i\in\Z_{[1,n]},
\]
where we have used $\d|Dv|^2\leq1/4$.
In particular, since $\vp\l_1\geq2/\d$, we have
\[
\frb{\frac{v_{111}}{\l_1}}^2=v_1^2\frb{\frac{4}{\vp}-\d\l_1}^2\leq\d^2v_1^2\l_1^2\leq\frac{\d}{4}\l_1^2.
\]
Combining the above estimates with $\sum_i\s_k^{ii}\l_i=kC_n^k$, we obtain
\begin{align*}
0\geq\sum_i\s_k^{ii}P_{ii}
&=-\frac{4kC_n^k}{\vp}
+\sum_i\s_k^{ii}\frb{\d\l_i^2-\frac{4v_i^2}{\vp^2}
-\frb{\frac{v_{11i}}{\l_1}}^2}
+\frac{1}{\l_1}\sum_i\s_k^{ii}(\wt\l_1)_{ii}
\\
&\geq-\frac{4kC_n^k}{\vp}
+\frac{7\d}{8}\sum_i\s_k^{ii}\l_i^2
-\frac{3}{2}\sum_i\s_k^{ii}\frb{\frac{v_{11i}}{\l_1}}^2
+\frac{3}{2}\sum_{i>1}\s_k^{ii}\frb{\frac{v_{11i}}{\l_1}}^2\\
&=-\frac{4kC_n^k}{\vp}
+\frac{7\d}{8}\sum_i\s_k^{ii}\l_i^2
-\frac{3}{2}\s_k^{11}\frb{\frac{v_{111}}{\l_1}}^2\\
&\geq-\frac{4kC_n^k}{\vp}+\frac{\d}{2}\s_k^{11}\l_1^2.
\end{align*}
By $\l_1\s_k^{11}\geq kC_n^k/n$ (Property \ref{prop.sk} \textit{(iv)}),
we get $\vp(x_0)\l_1\leq8n/\d$.
Thus $\Phi(x_0,\xi_0)\leq C$ in either case.
It follows that
\[
\vp(x)^4\l_{\max}(D^2v(x))
\leq\max_{\xi\in\p B_1}\Phi(x,\xi)\leq C
\quad\text{for any}\ x\in U.
\]
Together with $D^2v\geq-AI_n$ and $0<\vp\leq1$,
this proves \eqref{eqn.global-pogorelov}.

Finally, by \eqref{eqn.v-small} and \eqref{eqn.global-pogorelov}, we have
\[
\sup_{B_{rR}^+}|D^2u|=\sup_{B_r^+}|D^2v|
\leq16\sup_U(1-v)^4|D^2v|\leq C.
\]
Since $r$ and $C$ are independent of $R$, letting $R\to+\infty$, we obtain
$|D^2u|\leq C$ in $\R^n_+$. Together with \eqref{eqn.D2u-boundary}, \eqref{eqn.global-Du}
and Step 1, this proves \eqref{eqn.global-C2}.
\end{proof}

\section{The Liouville theorem}\label{sec.liouville-theorem}

In this section, we prove Theorem \ref{thm.s-k-Liouville}.
We begin with a lemma for linear uniformly elliptic equations in the half-space.
This lemma also follows from the results of Lian \cite{L26}
and of Li and Liu \cite[Theorem 2.1]{LL27},
the latter under the weaker assumption that $v$ has at most linear growth at infinity.
For completeness, we give a direct proof.

\begin{lemma}\label{lem.linear}
Let $0<\l\leq\L$
and let $(a^{ij}(x))$ be a continuous symmetric matrix field
satisfying $\l I_n\leq(a^{ij}(x))\leq\L I_n$ in $\R^n_+$.
Suppose that $v\in C^2(\R^n_+)\cap C^1(\ol{\R^n_+})$ satisfies
\[
\sum_{i,j=1}^n a^{ij}(x)v_{ij}=0\quad\text{in}\ \R^n_+,\quad
v=0\quad\text{on}\ \set{x_n=0}.
\]
If $|Dv|$ is bounded in $\R^n_+$, then $v=cx_n$ in $\R^n_+$ for some constant $c\in\R$.
\end{lemma}

\begin{proof}
For any $x\in\R^n_+$, since $|Dv|$ is bounded and $v(x',0)=0$, we have $|v(x)|\leq Cx_n$.
We claim that
\[
\lim_{R\to+\infty}\frac{v(Re_n)}{R}
=\inf_{x\in\R^n_+}\frac{v(x)}{x_n}=:c.
\]
Otherwise, there exist a constant $\ve_0>0$ and a sequence $R\to+\infty$
such that the functions $v_R(x):=v(Rx)/R-c x_n$ satisfy
\[
v_R\geq0\quad\text{in}\ \R^n_+
\quad\text{and}\quad
v_R(e_n)\geq2\ve_0.
\]
Since $|Dv_R|$ is uniformly bounded, there exists $\rho\in(0,1)$, independent of $R$,
such that
\[
v_R\geq \ve_0\quad\text{in}\ \ol{B_\rho(e_n)}.
\]
Choose $p>0$ such that $(p+2)\l>n\L$ and set
\[
P(x):=\ve_0\rho^p\frb{|x-e_n|^{-p}-1}
\quad\text{for any}\ x\in B_1(e_n)\sm\ol{B_\rho(e_n)}.
\]
Clearly, $P\leq v_R$ on the boundary of the annulus. Moreover,
\[
\sum_{i,j=1}^n a^{ij}(Rx)P_{ij}
\geq \ve_0p\rho^p|x-e_n|^{-p-2}\frb{(p+2)\l-n\L}
>0=\sum_{i,j=1}^n a^{ij}(Rx)(v_R)_{ij}.
\]
Thus $P\leq v_R$ in the annulus by the maximum principle.
For any fixed $x\in\R^n_+$, $x/R$ lies in the annulus for all sufficiently large $R$.
Since $P(0)=0$, letting $R\to+\infty$ along the above sequence, we obtain
\[
v(x)-c x_n\geq\lim_{R\to+\infty}RP(x/R)=DP(0)\cdot x=\ve_0p\rho^p x_n,
\]
contrary to the definition of $c$. This proves the claim.
Applying the claim to $-v$, we obtain
\[
\sup_{\R^n_+}\frac{v(x)}{x_n}=\lim_{R\to+\infty}\frac{v(Re_n)}{R}=c.
\]
Hence $v(x)=cx_n$ for any $x\in\ol{\R^n_+}$.
\end{proof}

\begin{proof}[Proof of Theorem \ref{thm.s-k-Liouville}]
We divide the proof into two steps.

\medskip

\textit{Step 1. The boundary Hessian estimate and the $k$-convexity of $u$.}
By continuity, the equation and \eqref{eqn.D2u>-AI} hold up to the boundary.
Fix any $x\in\ol{\R^n_+}$ such that $D_{x'}^2u(x)=I_{n-1}$ and write $\nu:=D_{x'}u_n(x)$.
After a rotation in the $x'$-variables, we have
\[
D^2u(x)=\op{diag}(I_{n-2},M_0),\quad
M_0:=\begin{pmatrix}
1&|\nu|\\
|\nu|&u_{nn}(x)
\end{pmatrix}.
\]
It follows from Lemma \ref{lem.sigma-block} that
\[
A_1\frb{u_{nn}(x)+A_0}-|\nu|^2=\det(M_0+A_0 I_2)=A_1^2.
\]
Consequently,
\begin{equation}\label{eqn.unn-boundary}
u_{nn}(x)=1+\frac{1}{A_1}|D_{x'}u_n(x)|^2.
\end{equation}
Since $M_0+AI_2\geq0$ by \eqref{eqn.D2u>-AI}, it follows from \eqref{eqn.unn-boundary} that
\begin{equation}\label{eqn.det-B+A}
0\leq\det(M_0+AI_2)=(1+A)\frb{1+A+\frac{|\nu|^2}{A_1}}-|\nu|^2
=(1+A)^2-\frac{A_0-A}{A_1}|\nu|^2.
\end{equation}
Since $A<A_0$, we obtain
\begin{equation}\label{eqn.uin-boundary}
|D_{x'}u_n(x)|\leq \frac{\sqrt{A_1}(1+A)}{\sqrt{A_0-A}}.
\end{equation}
Moreover, $M_0+A_0 I_2\geq(A_0-A)I_2>0$, so that $\l(D^2u(x))\in\G_k$
by Lemma \ref{lem.sigma-block}.

By the boundary condition, $D_{x'}^2u=I_{n-1}$ on $\set{x_n=0}$.
Thus \eqref{eqn.unn-boundary} and \eqref{eqn.uin-boundary} give
\eqref{eqn.D2u-boundary} with $C_0=C_0(n,k,A)$.
Furthermore, the set
\[
E:=\set{x\in\ol{\R^n_+}:\l(D^2u(x))\in\G_k}
\]
contains $\set{x_n=0}$ and is relatively open in $\ol{\R^n_+}$ by continuity.
By the equation and the Maclaurin inequalities (Property \ref{prop.sk} \textit{(iii)}), we have
\begin{equation}\label{eqn.sigma-j-lower}
\s_j(D^2u)\geq C_n^j\quad\text{in}\ E
\quad\text{for any}\ j\in\Z_{[1,k]}.
\end{equation}
By continuity, these inequalities hold on $\ol E$, so that $E$ is also relatively closed.
Since $\ol{\R^n_+}$ is connected, $E=\ol{\R^n_+}$ and hence $u$ is $k$-convex in $\R^n_+$.
By the local ellipticity of $\s_k$ in $\G_k$ and \cite[Lemma 17.16]{GT01},
we obtain $u\in C^\infty(\R^n_+)$.

\medskip

\textit{Step 2. The rigidity assertion.}
Set $\wt u(x):=u(x)-u_n(0)x_n$.
Since $D\wt u(0)=0$, $D^2\wt u=D^2u$ and $\wt u(x',0)=u(x',0)$,
we may apply Lemma \ref{lem.global-C2} to $\wt u$ to obtain
\begin{equation}\label{eqn.D2u-C}
|D^2u|=|D^2\wt u|\leq C(n,k,A)
\quad\text{in }\R^n_+.
\end{equation}
Combining \eqref{eqn.sigma-j-lower} with \eqref{eqn.D2u-C},
we see that $\l(D^2u)$ lies in a compact subset of $\G_k$
depending only on $n$, $k$ and $A$.
Consequently, by Property  \ref{prop.sk} \textit{(ii)},
the linearized operator $L_u$ is uniformly elliptic in $\R^n_+$,
with ellipticity constants depending only on $n$, $k$ and $A$.

For any $i\in\Z_{[1,n-1]}$, let $v(x):=u_i(x)-x_i$.
Differentiating the equation and the boundary condition in \eqref{eqn.sk-half}
with respect to $x_i$, we obtain
\[
L_uv=0\quad\text{in}\ \R^n_+,\quad v=0\quad\text{on}\ \set{x_n=0}.
\]
Since $|Dv|$ is bounded by \eqref{eqn.D2u-C},
Lemma \ref{lem.linear} gives a constant $\a_i\in\R$ such that
\[
u_i(x)=x_i+\a_i x_n\quad\text{for any}\ x\in\R^n_+.
\]
Writing $\a:=(\a_1,\a_2,\dots,\a_{n-1})$, we have $D_{x'}\frb{u(x)-\frac{1}{2}|x'|^2-(\a\cdot x')x_n}=0$
and thus
\[
u(x)=\frac{1}{2}|x'|^2+(\a\cdot x')x_n+f(x_n)\quad\text{for any}\ x\in\R^n_+,
\]
where $f(x_n):=u(0,x_n)$.
In particular, $f(0)=0$ and $f'(0)=u_n(0)$.
Since $D_{x'}^2u=I_{n-1}$ and $D_{x'}u_n=\a$ throughout $\R^n_+$,
\eqref{eqn.unn-boundary} and \eqref{eqn.uin-boundary} give
\begin{gather*}
f''(x_n)
=u_{nn}(x)
=1+\frac{|\a|^2}{A_1}\quad\text{for any}\ x_n>0,
\\
|\a|^2
=|D_{x'}u_n|^2
\leq\frac{A_1(1+A)^2}{A_0-A}.
=\frac{(n-1)(1+A)^2}{n-k-(k-1)A}.
\end{gather*}
Integrating twice, we obtain
\[
f(x_n)=\frac{1}{2}\frb{1+\frac{(k-1)|\a|^2}{n-1}}x_n^2+u_n(0)x_n.
\]
This proves \eqref{eqn.u-quadratic} with $c=u_n(0)$ and completes the proof.
\end{proof}

\subsection*{Acknowledgments}

This work was partially supported by NSFC 12171389 and NSFC 11801015.

\subsection*{Declaration of AI use}

Both the problem studied in this paper
and the main ideas of the proof were developed by the authors
based on their May 2026 work on the half-space problem \cite{LW26a}.
In particular, motivated by the work of Jia and Ma \cite{JM25b},
we proposed working directly with the original solution
on the entire half-space before rescaling,
deriving the boundary gradient and Hessian estimates
from the equation, the boundary data, and semiconvexity
without invoking the comparison principle,
and obtaining the interior gradient estimate
using a suitable auxiliary function and semiconvexity.

During the preparation of this work,
the second author used GPT-6.3 to assist in refining the mathematical arguments,
clarifying technical details of the proofs,
identifying potential gaps (e.g., $\set{u<h}$ may be unbounded),
and improving the language of the manuscript.
Both authors take full responsibility for the final manuscript.

\renewcommand\refname{References}


\begin{thebibliography}{22}
\small

\bibitem[BCGJ03]{BCGJ03}
J.-G. Bao, J.-Y. Chen, B. Guan, and M. Ji,
Liouville property and regularity of a Hessian quotient equation,
Amer. J. Math., Vol. 125, No. 2 (2003), 301--316.

\bibitem[C58]{C58}
E. Calabi,
Improper affine hyperspheres of convex type and a generalization of a theorem by K. J\"orgens,
Michigan Math. J., Vol. 5, No. 2 (1958), 105--126.

\bibitem[CD23]{CD23}
J.-C. Chu and S. Dinew,
Liouville theorem for a class of Hessian equations,
arXiv:2306.13825 (2023).

\bibitem[CJ26]{CJ26}
N. Cao and F.-D. Jiang,
Liouville theorem for the Hessian quotient equations $\s_n/\s_k=1$,
arXiv:2612.02297 (2026).

\bibitem[CNS85]{CNS85}
L. Caffarelli, L. Nirenberg, and J. Spruck,
The Dirichlet problem for nonlinear second order elliptic equations, III:
Functions of the eigenvalues of the Hessian,
Acta Math., Vol. 155, No. 3--4 (1985), 261--301.

\bibitem[CY10]{CY10}
S.-Y. A. Chang and Y. Yuan,
A Liouville problem for the Sigma-2 equation,
Discrete Contin. Dyn. Syst., Vol. 28, No. 2 (2010), 659--664.

\bibitem[CY86]{CY86}
S.-Y. Cheng and S.-T. Yau,
Complete affine hypersurfaces. Part I. The completeness of affine metrics,
Comm. Pure Appl. Math., Vol. 39, No. 6 (1986), 839--866.

\bibitem[GT01]{GT01}
D. Gilbarg and N. S. Trudinger,
Elliptic Partial Differential Equations of Second Order,
Classics in Mathematics, Springer-Verlag, Berlin, 2001.

\bibitem[HJ26]{HJ26}
J.-C. Hu and H.-M. Jiao,
A Liouville theorem for the real $k$-Hessian equation with a one-sided growth condition,
arXiv:2610.35565 (2026).

\bibitem[J54]{J54}
K. J\"orgens,
\"Uber die L\"osungen der Differentialgleichung $rt-s^2=1$,
Math. Ann., Vol. 127, No. 1 (1954), 130--134.

\bibitem[JM25a]{JM25a}
X.-B. Jia and S.-S. Ma,
The Liouville theorem for sum Hessian equations in half spaces,
Nonlinear Anal., Vol. 251 (2025), 113692.

\bibitem[JM25b]{JM25b}
X.-B. Jia and S.-S. Ma,
The Liouville theorem for $k$-Hessian equations in the half space,
Calc. Var. Partial Differential Equations, Vol. 64, No. 6 (2025), 192.

\bibitem[JM25c]{JM25c}
X.-B. Jia and S.-S. Ma,
The Pogorelov estimate and Liouville theorem for parabolic $k$-Hessian equations in half spaces,
Bull. Malays. Math. Sci. Soc., Vol. 48, No. 4 (2025), 117.

\bibitem[JYW26]{JYW26}
X.-B. Jia, W.-F. Yang, and F.-F. Wang,
Pogorelov estimates and Liouville theorem for Hessian quotient equations in half space,
Front. Math., published online (2026), doi:10.1007/s11464-025-0163-4.

\bibitem[L26]{L26}
Y.-Y. Lian,
Liouville theorems for fully nonlinear elliptic equations on half-spaces,
Potential Anal., Vol. 65, No. 1 (2026), 13.

\bibitem[LL27]{LL27}
D.-S. Li and R.-L. Liu,
Liouville type theorems for fully nonlinear elliptic equations in exterior domains in half spaces,
J. Differential Equations, Vol. 494 (2027), 115035.

\bibitem[LR23]{LR23}
Y. Liu and C.-Y. Ren,
Pogorelov type $C^2$ estimates for sum Hessian equations and a rigidity theorem,
J. Funct. Anal., Vol. 284, No. 1 (2023), 109726.

\bibitem[LRW16]{LRW16}
M. Li, C.-Y. Ren, and Z.-Z. Wang,
An interior estimate for convex solutions and a rigidity theorem,
J. Funct. Anal., Vol. 270, No. 7 (2016), 2691--2714.

\bibitem[LS26]{LS26}
S.-Y. Lu and M. Sroka,
On Liouville's theorem for the Hessian quotient equation $\s_2/\s_1$,
Int. Math. Res. Not. IMRN, Vol. 2026, No. 21 (2026), rnag263.

\bibitem[LT94]{LT94}
M. Lin and N. S. Trudinger,
On some inequalities for elementary symmetric functions,
Bull. Austral. Math. Soc., Vol. 50, No. 2 (1994), 317--326.

\bibitem[LW26a]{LW26a}
Z.-S. Li and K. Wu,
A Liouville theorem for semi-convex solutions of the $k$-Hessian equation in the half space,
submitted (2026).

\bibitem[LW26b]{LW26b}
Z.-S. Li and K. Wu,
Interior Hessian estimates for the quadratic Hessian equation,
arXiv:2608.23233 (2026).

\bibitem[LW26c]{LW26c}
Z.-S. Li and K. Wu,
A concavity inequality and interior $C^2$ estimate for Hessian quotient equations,
arXiv:2608.17405 (2026).

\bibitem[M18]{M18}
C. Mooney,
The Monge--Amp\`ere equation,
Rend. Semin. Mat. Univ. Politec. Torino, Vol. 76, No. 1 (2018), 93--113.

\bibitem[P72]{P72}
A. V. Pogorelov,
On the improper convex affine hyperspheres,
Geom. Dedicata, Vol. 1, No. 1 (1972), 33--46.

\bibitem[P78]{P78}
A. V. Pogorelov,
The Minkowski Multidimensional Problem,
translated by V. Oliker, Scripta Series in Mathematics,
V. H. Winston \& Sons, Washington, D.C., 1978.

\bibitem[QYZZ26]{QYZZ26}
G.-H. Qiu, J. Yan, X.-C. Zhou, and R.-X. Zhu,
Rigidity for semiconvex entire solutions of Hessian quotient equations,
arXiv:2611.31992 (2026).

\bibitem[RS26]{RS26}
C.-Y. Ren and X.-L. Sun,
Rigidity of convex entire solutions to sum Hessian equations,
arXiv:2610.33397 (2026).

\bibitem[S14]{S14}
O. Savin,
A localization theorem and boundary regularity for a class of degenerate
Monge--Amp\`ere equations,
J. Differential Equations, Vol. 256, No. 2 (2014), 327--388.

\bibitem[SY22]{SY22}
R. Shankar and Y. Yuan,
Rigidity for general semiconvex entire solutions to the sigma-2 equation,
Duke Math. J., Vol. 171, No. 15 (2022), 3201--3214.

\bibitem[SY25]{SY25}
R. Shankar and Y. Yuan,
Hessian estimates for the sigma-2 equation in dimension four,
Ann. of Math. (2), Vol. 201, No. 2 (2025), 489--513.

\bibitem[Z25]{Z25}
R.-J. Zhang,
$C^2$ estimates for $k$-Hessian equations and a rigidity theorem,
Adv. Math., Vol. 480, Part A (2025), 110488.

\bibitem[Zhou23]{Zhou23}
Z.-W. Zhou,
A Liouville theorem of the $2$-Hessian equation in half-space,
J. Math. Anal. Appl., Vol. 528, No. 2 (2023), 127563.

\bibitem[ZBW21]{ZBW21}
Z.-W. Zhou, J.-G. Bao, and B. Wang,
A Liouville theorem of parabolic Monge--Amp\`ere equations in half-space,
Discrete Contin. Dyn. Syst., Vol. 41, No. 4 (2021), 1561--1578.

\bibitem[ZZ26]{ZZ26}
X.-C. Zhou and R.-X. Zhu,
Rigidity for convex entire solutions to the $k$-Hessian equation,
arXiv:2609.20445 (2026).

\end{thebibliography}
\end{document}